\documentclass[11pt]{amsart}
\usepackage{amsmath,amssymb,amsthm}
\usepackage[margin=2.7cm]{geometry}
\usepackage{xcolor} 
\newtheorem{theorem}{Theorem}[section]
\newtheorem{lemma}[theorem]{Lemma}
\newtheorem{proposition}[theorem]{Proposition}
\newtheorem{corollary}[theorem]{Corollary}
\theoremstyle{definition}

\newtheorem{example}[theorem]{Example}
\newtheorem{remark}[theorem]{Remark}
\newcommand{\C}{\mathbb C}
\newcommand{\PP}{\mathbb P}
\newcommand{\cO}{\mathcal O}
\newcommand{\cM}{\mathcal M}

\begin{document}
\title[An algebraic formula for the Milnor number]{An algebraic formula
for the Milnor number of an isolated complete intersection singularity}
\author{Michelle F. Z. Morgado}
\address{Michelle F. Z. Morgado\\ Instituto de Bioci\^encias, Letras e  Ci\^encias Exatas.\\Universidade Estadual Paulista-UNESP, Brasil.}
\email{m.morgado@unesp.br}
\author{Jos\'e Seade}
\address{Instituto de Matem\'aticas-Cuernavaca, Universidad Nacional Aut\'onoma de M\'exico.}
\email{jseade@im.unam.mx}
\date{}
\dedicatory{\begin{minipage}{\textwidth}\raggedleft\vspace*{2ex} To the memory of Roberto Callejas-Bedregal,\\
whose ideas were the genesis of this paper.
\end{minipage}}
\begin{abstract}
Let $(X,0)\subset(\C^N,0)$ be an isolated complete intersection
singularity defined by $f=(f_1,\dots,f_r)$, and let
$\cM=JM(f)+I_X\cO^r\subset\cO^r_{\C^N,0}$, a module of finite colength.
We prove that
\[
\mu(X,0)=\sum_{j=0}^{r-1}(-1)^j\binom rj\,e^j(\cO^r/\cM),
\]
where $e^0,\dots,e^{r-1}$ are the associated Buchsbaum--Rim
multiplicities of Kleiman--Thorup and Kirby--Rees; $e^0$ is the
ordinary Buchsbaum--Rim multiplicity. For hypersurfaces ($r=1$) the
formula reduces to the classical identity $\mu=\dim_{\C}\cO/J(f)$.
The L\^e--Greuel formula computes $\mu(X,0)$ recursively, from
colengths of determinantal ideals along an auxiliary flag of complete
intersections or of hyperplane sections; our formula involves a single
module on the ambient space and no auxiliary flag.

\end{abstract}
\maketitle

\section*{Introduction}

For an isolated hypersurface singularity $f:(\C^N,0)\to(\C,0)$,
Milnor showed that the Milnor number is algebraic,
$\mu(f)=\dim_{\C}\cO_{\C^N,0}/J(f)$, where $J(f)$ is the Jacobian
ideal~\cite{Milnor}. For isolated complete intersection singularities
the first algebraic formula is due to L\^e D\~ung Tr\'ang~\cite{Le}
and Greuel~\cite{Greuel}: if $X'=\{f_1=\dots=f_{r-1}=0\}$ and
$X=X'\cap\{f_r=0\}$ are isolated complete intersection singularities, then
\[
 \mu(X',0)+\mu(X,0)=\dim_{\C}\cO_{\C^N,0}\big/
 \bigl(f_1,\dots,f_{r-1},\,J_r(f_1,\dots,f_r)\bigr),
\]
where $J_r(f_1,\dots,f_r)$ is generated by the $r\times r$ minors of
the Jacobian matrix; see also \cite[Section~5.A]{Looijenga}. With $f_r$ a general linear form, this determines
the Milnor number of $X'$ from that of its hyperplane section and the
colength of a determinantal ideal; iterating it computes $\mu$ through
successive sections, down to a zero-dimensional complete intersection.
Gaffney~\cite{Gaffney} (see also Gaffney--Kleiman~\cite{GK}) recast
the formula through the Buchsbaum--Rim multiplicity of the Jacobian
module, so that the iteration expresses $\mu$ as an alternating sum of
Buchsbaum--Rim multiplicities of the Jacobian modules of successive
sections (Section~4).

We give an algebraic formula of a different kind. It involves the
single module $\cM=JM(f)+I_X\cO^r$ on the ambient space and no
hyperplane sections: $\mu(X,0)$ is the alternating binomial combination
of the associated Buchsbaum--Rim multiplicities of $\cM$ in
Theorem~\ref{t:main}.

Two kinds of auxiliary flags occur in the classical formulas. In
Greuel's version \cite[Corollary~5.5]{Greuel}, the flag consists of the
complete intersections $\{f_1=\dots=f_i=0\}$, $1\le i\le r$, defined by
the first $i$ equations after a generic linear change of the generators
$f_1,\dots,f_r$. In the version with a general linear form, and in its
Buchsbaum--Rim reformulation by Gaffney, it is a flag of generic
hyperplane sections of $X$. Theorem~\ref{t:main} requires neither: each
associated multiplicity $e^j(\cO^r/\cM)$ depends only on the ideal $I_X$
and is invariant under analytic changes of coordinates
(Proposition~\ref{p:invariance}).

\section{Main result}

Let
$f=(f_1,\dots,f_r):(\C^N,0)\to(\C^r,0)$
define an isolated complete intersection singularity $X=f^{-1}(0)$
of dimension $d=N-r\geq0$, with $r\geq1$. When $d=0$, we allow
an Artinian complete intersection and use the convention
$\mu(X,0)=\operatorname{length}\cO_X-1$, the reduced zeroth Betti
number of its Milnor fiber. Put $\cO=\cO_{\C^N,0}$,
$I_X=(f_1,\dots,f_r)$, and let $JM(f)\subset\cO^r$ be the Jacobian
module generated by the columns of the Jacobian matrix of $f$. Set
\[
\cM=JM(f)+I_X\cO^r\subset\cO^r.
\]
Since $X$ has an isolated singularity, $\cO^r/\cM$ has finite length.
The starting point is the identity $\mu(X,0)=\mu(X_0,S)$ of
\cite[Lemma~3.5 and Theorem~3.6]{CCMS}, obtained from the Cayley--Bedregal
construction, between the Milnor number of $X$ and Parusi\'nski's
generalized Milnor number \cite{Par} of an associated hypersurface
$X_0$ along its compact singular set $S$. The singular
scheme of $X_0$ is determined by the module $\cM$ (Section~2).
Aluffi's description of the generalized Milnor number in terms of
Segre classes, combined with the geometric theory of Kleiman and
Thorup, yields a formula for $\mu(X,0)$ solely in terms of the
associated Buchsbaum--Rim multiplicities of $\cM$.

Let $\mathcal S=\operatorname{Sym}(\cO^r)=\cO[T_1,\dots,T_r]$,
let $\mathcal R(\cM)\subset \mathcal S$ be the Rees algebra of $\cM$, the
subalgebra generated by $\cM\subset \mathcal S_1$, and consider the
Buchsbaum--Rim function of two variables
\[
\Lambda(p,q)=\operatorname{length}\bigl(\mathcal S_{p+q}/\mathcal R(\cM)_p\,\mathcal S_q\bigr).
\]
For $p,q\gg0$ it is a polynomial of total degree at most $n=N+r-1$, and the
\emph{associated Buchsbaum--Rim multiplicities} $e^j(\cO^r/\cM)$,
$0\le j\le n$, are defined by writing its homogeneous part of degree
$n$ as
\[
\sum_{j=0}^{n}\frac{e^j(\cO^r/\cM)}{(n-j)!\,j!}\,p^{n-j}q^j .
\]
Kleiman--Thorup \cite{KT} and Kirby--Rees \cite{KirbyRees} proved that
$e^j=0$ for $j\ge r$ and that $e^0(\cO^r/\cM)=e_{BR}(\cM)$; the sequence
$e^0\ge e^1\ge\cdots\ge e^{r-1}\ge0$ is descending.

\begin{theorem}\label{t:main}
With the notation above,
\begin{equation}\label{e:main-assoc}
\mu(X,0)=\sum_{j=0}^{r-1}(-1)^j\binom rj\,e^j(\cO^r/\cM).
\end{equation}
\end{theorem}

Let $B_0$ be a sufficiently small ball centered at the origin and set
$W=B_0\times\PP^{r-1}$. Write $[\varphi_1:\cdots:\varphi_r]$ for the
homogeneous coordinates on $\PP^{r-1}$ and put
$\ell=c_1(\cO_{\PP^{r-1}}(1))$, also for its pullback to $W$.
Each $m=(m_1,\dots,m_r)\in\cO^r$ determines a section
$\rho(m)=\sum_i\varphi_i m_i$ of $\cO_W(1)$. Let $Y\subset W$ be the
subscheme defined by $\rho(\cM)$. Equivalently, its ideal is generated by
\begin{equation}\label{e:idealY}
f_1,\dots,f_r,\qquad
\sum_{i=1}^r\varphi_i\frac{\partial f_i}{\partial x_j},
\quad j=1,\dots,N.
\end{equation}
Its support is contained in the compact fiber over the origin.

Let
\[
\pi:B=\operatorname{Bl}_Y W\longrightarrow W
\]
be the blow-up, with exceptional divisor $D$. In the terminology of Kleiman and Thorup,
$W=\operatorname{Projan}\mathcal R(\cO^r)$, and $B$ is its blow-up
along the ideal $\rho(\cM)$. We put
\begin{equation}\label{e:ellprime}
\ell'=\ell-D.
\end{equation}
Let $Q=\operatorname{Projan}\mathcal R(\cM)$. The blow-up resolves
the rational map from $W$ to $Q$ induced by the generators of $\cM$,
and gives a natural morphism $q:B\to Q$ with
$$
q^*\cO_Q(1)\simeq\pi^*\cO_W(1)\otimes\cO_B(-D).
$$
Thus $\ell'=c_1(q^*\cO_Q(1))$. In general $B$ and $Q$ are different
spaces; the intersection numbers below are computed on $B$, with
the two tautological classes pulled back from $W$ and $Q$.
See \cite{KT} and \cite[Figure~1 and formula~(5.2)]{KleimanBR}.
For $0\leq j\leq N+r-2$ put
\begin{equation}\label{e:Ej}
E_j(\cM)=\int_D\ell^j(\ell')^{N+r-2-j}.
\end{equation}
Since $\ell^r=0$, we have $E_j=0$ for $j\ge r$.

All integrals below mean the degrees of the zero-dimensional
components of the indicated classes with compact support on $Y$ or
$D$. In particular, notation such as $\int_W\alpha\cap s(Y,W)$
means the degree computed on the compact support $Y$, and does not
require $W$ to be proper.

Since $Y$ is supported in the compact fibre $\{0\}\times\PP^{r-1}$,
the exceptional divisor and the Segre cycles used below are proper over
the origin. Their degrees are local intersection numbers, unchanged
when $B_0$ is shrunk. The analytic blow-up is the relative Proj of the
Rees algebra of the ideal $\rho(\cM)$; equivalently, it is the
restriction over this neighbourhood of the Kleiman--Thorup Rees-algebra
construction. The tautological line bundles are therefore the same, and
the intersection numbers are precisely those used to compute the
Buchsbaum--Rim multiplicities in \cite{KT}.

These intersection numbers occur in the geometric formula of
Kleiman and Thorup for the Buchsbaum--Rim multiplicity. Here their
formula gives
\begin{equation}\label{e:BR}
e_{BR}(\cM)=\sum_{j=0}^{r-1}E_j(\cM).
\end{equation}
Indeed, the general Kleiman--Thorup sum runs through all complementary
powers of the two tautological classes, while the terms containing
$\ell^j$ with $j\geq r$ vanish because $\ell^r=0$ on $\PP^{r-1}$.

\begin{lemma}\label{l:assoc}
For $0\le j\le r-1$,
\[
e^j(\cO^r/\cM)=\sum_{i=j}^{r-1}E_i(\cM),
\qquad\text{equivalently}\qquad
E_j(\cM)=e^j(\cO^r/\cM)-e^{j+1}(\cO^r/\cM),
\]
with the convention $e^r=0$.
\end{lemma}

\begin{proposition}\label{p:geometric}
The Milnor number also admits the following equivalent expressions:
\begin{equation}\label{e:main}
\mu(X,0)=\sum_{j=0}^{r-1}(-1)^j\binom{r-1}{j}E_j(\cM),
\end{equation}
and, on the blow-up,
\begin{equation}\label{e:main-blowup}
\mu(X,0)=(-1)^{r-1}\int_B(\ell')^{N-1}D^r.
\end{equation}
\end{proposition}

Theorem~\ref{t:main}, Lemma~\ref{l:assoc} and
Proposition~\ref{p:geometric} are proved in Section~2.

Thus the Buchsbaum--Rim multiplicity and the Milnor number are two
different linear combinations of the same invariants:
\[
e_{BR}(\cM)=e^0(\cO^r/\cM)=\sum_jE_j(\cM),\qquad
\mu(X,0)=\sum_j(-1)^j\binom rj\,e^j(\cO^r/\cM).
\]
For $r=1$ both reduce to $e(J(f)+(f))$, and for $r=2$ the theorem
reads $\mu(X,0)=e_{BR}(\cM)-2e^1(\cO^2/\cM)$.

The associated multiplicities are independent of the choice of defining
equations and of local coordinates in the ambient space.

\begin{proposition}[Independence of the defining equations]
\label{p:invariance}
Let $f$ and $f'$ be two systems of $r$ generators of $I_X$. Then
$f'=Af$ for some $A\in\operatorname{GL}_r(\cO)$, and
$\cM(f')=A\,\cM(f)$, where $\cM(f)=JM(f)+I_X\cO^r$. Consequently the
associated multiplicities $e^j(\cO^r/\cM)$ depend only on the ideal
$I_X$, and they are invariant under analytic changes of coordinates of
$(\C^N,0)$.
\end{proposition}
\begin{proof}
Since $I_X$ has height $r$, any $r$ generators are minimal, so by
Nakayama's lemma they differ by an invertible matrix $A$.
For each coordinate $x_j$, differentiating $f'=Af$ gives
\[
\frac{\partial f'}{\partial x_j}
=A\frac{\partial f}{\partial x_j}
+\frac{\partial A}{\partial x_j}f.
\]
The second summand lies in $I_X\cO^r$, and
$A(I_X\cO^r)=I_X\cO^r$; hence
$\cM(f')=A\cM(f)$. The automorphism of $\cO^r$ given by $A$ extends to
an automorphism of $\mathcal S=\operatorname{Sym}(\cO^r)$ carrying
$\mathcal R(\cM(f))$ onto $\mathcal R(\cM(f'))$, so the two
Buchsbaum--Rim functions $\Lambda(p,q)$ coincide. Under an analytic
change of coordinates $\phi$, the Jacobian matrix of $f\circ\phi$ is
$(Df\circ\phi)\,D\phi$ with $D\phi$ invertible, so its column module is
the pull-back of $JM(f)$ by the ring isomorphism $\phi^*$; the same holds
for $I_X\cO^r$, and lengths are preserved.
\end{proof}

For a germ of map $f$, write $\operatorname{corank}(df_0)=r-\operatorname{rank}(df_0)$;
thus $X$ is smooth at $0$ exactly when the corank is $0$. The last
associated multiplicity detects whether the differential vanishes.

\begin{proposition}\label{p:last}
Let $g=\sum_i\varphi_if_i$ be a general linear combination. Then
\[
e^{r-1}(\cO^r/\cM)=E_{r-1}(\cM)=e\bigl(J(g)+I_X\bigr),
\]
where the right-hand side is the Samuel multiplicity, taken to be $0$
when $J(g)+I_X=\cO$. In particular $e^{r-1}(\cO^r/\cM)=0$ if $df_0\neq0$,
and $e^{r-1}(\cO^r/\cM)\geq1$ if $df_0=0$.
\end{proposition}

\begin{proof}
The first equality is Lemma~\ref{l:assoc} with $j=r-1$, and the second
is Remark~\ref{r:generic} below. If $df_0\neq0$, a general $\varphi$
gives $dg(0)\neq0$, so $J(g)+I_X=\cO$. If $df_0=0$, then
$J(g)+I_X\subset\mathfrak m$ for every $\varphi$. On $X\setminus\{0\}$
the differentials $df_1,\dots,df_r$ are linearly independent, so $dg$
does not vanish there for $\varphi\neq0$; hence the zero set of
$J(g)+I_X$ is $\{0\}$, the ideal is $\mathfrak m$-primary, and its
multiplicity is at least one.
\end{proof}

\begin{corollary}\label{c:ranktwo}
Let $r=2$. Then $e_{BR}(\cM)-\mu(X,0)=2e^1(\cO^2/\cM)\geq0$. Moreover,
$e_{BR}(\cM)=\mu(X,0)$ if and only if $\operatorname{corank}(df_0)\leq1$,
and $e_{BR}(\cM)\geq\mu(X,0)+2$ if $\operatorname{corank}(df_0)=2$.
\end{corollary}

\begin{proof}
The identity is Theorem~\ref{t:main} for $r=2$, and the rest follows
from Proposition~\ref{p:last}, since $\operatorname{corank}(df_0)=2$
means $df_0=0$.
\end{proof}

\section{Proof of the main result}

\subsection{Reduction to the associated hypersurface}
Consider the hypersurface
\[
X_0=\left\{(x,[\varphi])\in W:\sum_{i=1}^r\varphi_i f_i(x)=0\right\},
\]
which is the hypersurface associated with $f$ by the construction
introduced in \cite{CBMS}.
Its singular set is
\[
S=\{0\}\times\PP(K),\qquad
K=\left\{\varphi\in(\C^r)^\vee:\sum_i\varphi_i df_i(0)=0\right\}.
\]
By the complete-intersection/hypersurface comparison established in
\cite[Lemma~3.5 and Theorem~3.6]{CCMS},
\begin{equation}\label{e:cayley}
\mu(X,0)=\mu(X_0,S),
\end{equation}
where the right-hand side is Parusi\'nski's generalized Milnor number
of $X_0$ along the compact singular set $S$. This is the input from
our previous work which connects the ICIS with the associated
hypersurface; the remainder of the proof is intersection-theoretic.

\begin{remark}[On the proof of \eqref{e:cayley}]\label{r:cayley}
In \cite[Lemma~3.5]{CCMS} the equality is proved as follows. By finite
contact determinacy and Artin approximation, $(X,0)$ is realised as the
only singular point of a complete intersection $Z'$ in projective space,
defined by a regular section of a split bundle. The Cayley hypersurface
$X'$ of $Z'$ is singular exactly along the fibre over this point, and a
neighbourhood of that fibre is identified with a neighbourhood of $S$ in
$X_0$, compatibly with the tautological line bundles. Taking degrees in
Aluffi's comparison of Milnor classes \cite[Corollary~3.6]{AluffiCSM},
in the analytic form \cite[Theorem~1.7]{CCMS}, gives
$\deg M_0(X')=\mu(X,0)$; by \cite[Proposition~1.6]{Par} this degree is
$\mu(X_0,S)$. There is also a topological interpretation
\cite[Theorem~3.4]{CCMS}: if $\mathcal H_0$ and $\mathcal H_t$ are the
Cayley hypersurfaces in $B_0\times\PP^{r-1}$ of $X$ and of a Milnor
fibre $f^{-1}(t)$, the projection to $B_0$ has fibre $\PP^{r-1}$ over
the zero set and $\PP^{r-2}$ over its complement, and
$\chi(\mathcal H_t)-\chi(\mathcal H_0)=(-1)^{N-r}\mu(X,0)$.
\end{remark}

\subsection{The singular subscheme}
In the affine chart $\varphi_r=1$, the hypersurface $X_0$ is defined by
\[
g=f_r+\sum_{i<r}\varphi_i f_i.
\]
Its singular subscheme is defined by
\[
g,\qquad
\frac{\partial g}{\partial\varphi_i}=f_i\quad(i<r),\qquad
\frac{\partial g}{\partial x_j}
=\sum_i\varphi_i\frac{\partial f_i}{\partial x_j}.
\]
Since $g,f_1,\dots,f_{r-1}$ generate $I_X$ on this chart, this is
exactly the ideal \eqref{e:idealY}. Hence the singular subscheme of
$X_0$ is precisely $Y$.

\subsection{Parusi\'nski's number and the Segre class}
We first justify the analytic version of Aluffi's formula
\cite[Proposition~2.1]{AluffiDuke}; see also
\cite[Section~6.3.3, Proposition~6.3.10]{AluffiSurvey}. All Segre classes below may be
read in homology on their compact support.

The identity in the following lemma is also a special case of
\cite[Theorem~4.8]{Liao}, which treats hypersurface sections of
possibly singular spaces by means of conormal jets and local Euler
obstructions. In Liao's formula, take the underlying space to be the
smooth ambient manifold $W$. Then $\operatorname{Eu}_W=\mathbf{1}_W$,
the conormal space is the zero section, and the corresponding
conormal-jet singular scheme identifies with the ordinary singular
scheme $Y=Z(j^1\sigma)$, locally defined by $(\sigma,d\sigma)$.
With the sign convention for
Parusi\'nski's generalized Milnor number used here, taking the
localized degree gives exactly \eqref{e:mu-class} below. We include
a direct analytic proof tailored to the local situation of this paper.

\begin{lemma}[The analytic Aluffi--Parusi\'nski formula]
Let $X_0$ be a hypersurface in a complex manifold $W$ of dimension $n$,
defined by a holomorphic section $\sigma$ of a line bundle $L$. Let $Y$
be its singular scheme and assume that its support $S$ is compact.
Then
\begin{equation}\label{e:mu-class}
\mu(X_0,S)=\int_S c(T^*W\otimes L)\cap s(Y,W).
\end{equation}
\end{lemma}

\begin{proof}
Put $E=T^*W\otimes L$. By \cite[Lemma~1.1 and Definition~1.2]{Par},
$\mu(X_0,S)$ is the localized Euler number of the smooth section
$\nabla'\sigma$ of $E$, where $\nabla$ is a Hermitian connection on $L$.
For disconnected $S$ we sum the localized indices.
In a holomorphic frame, $\sigma=ge$ and
$\nabla'\sigma=(dg+g\theta)e$, with $\theta$ smooth.
The curve selection lemma and the chain rule give
$|g|/\|dg\|\to0$ near $S$ off the critical set: along an analytic arc
on which $g$ is not identically zero, the order of $g$ is strictly
larger than the minimum order of its partial derivatives. Near a
point of $S$, the critical set of $g$ is contained in $g^{-1}(0)$.

Let $\rho:V\to W$ be the composite of a resolution with the analytic blow-up of $Y$ which is an isomorphism off $S$; thus $V$ is
smooth and $I_Y\cO_V=\cO_V(-A)$ for an effective Cartier divisor $A$.
Locally, with $h$ an equation of $A$, write
$\rho^*g=ha$ and $\rho^*(\partial_i g)=hb_i$.
Since $I_Y=(g,J(g))$, the functions $a,b_1,\ldots,b_n$ have no common
zero. The preceding limit implies $a=0$ on the support of $A$.
Consequently the section $\rho^*(\nabla'\sigma)$ divided by the canonical
section of $\cO_V(A)$ is a nowhere-zero smooth section of
$\rho^*E\otimes\cO_V(-A)$ near $A$. Here the differential is pulled
back as a section of $\rho^*E$, not as a differential form on $V$.
It determines a complex line subbundle $\cO_V(A)\hookrightarrow\rho^*E$
with quotient $Q$ of rank $n-1$.

Choose a compact neighborhood of $S$ with smooth boundary on which
the original section has no zeros except on $S$. Its inverse image
has the same boundary under $\rho$. Naturality of the relative Euler
class and the degree-one property of $\rho$ identify the two localized
Euler numbers. Near $A$, split $\rho^*E$ smoothly as
$\cO_V(A)\oplus Q$. In this splitting the lifted section is the
canonical divisor section in the first summand and zero in the second.
By multiplicativity of Thom classes, its relative Euler class is the
relative Euler class of the divisor section multiplied by $c_{n-1}(Q)$.
The former is Poincar\'e dual to the divisor cycle $[A]$, with its
multiplicities. Hence the localized Euler number is
\[
\int_A c_{n-1}(Q)
=\int_A\left\{\frac{\rho^*c(E)}{1+c_1(\cO_V(A))}\right\}_{n-1}.
\]
By the blow-up description of the Segre class and the projection
formula, $s(Y,W)=\rho_*([A]/(1+c_1(\cO_V(A))))$, with push-forward to
$S$. This proves \eqref{e:mu-class}.
\end{proof}

In our situation $L=\cO_W(1)$. Since the cotangent bundle of $B_0$ is
trivial of rank $N$, while the Euler sequence gives
\[
c\bigl(\Omega_{\PP^{r-1}}(1)\bigr)=(1+\ell)^{-1},
\]
we obtain
\[
c(T^*W\otimes\cO(1))
=(1+\ell)^N(1+\ell)^{-1}=(1+\ell)^{N-1}.
\]
Together with \eqref{e:cayley}, this gives
\begin{equation}\label{e:segre-form}
\mu(X,0)=\int_W(1+\ell)^{N-1}\cap s(Y,W).
\end{equation}

\begin{remark}[Aluffi--Parusi\'nski]\label{r:aluffi-par}
Formula \eqref{e:segre-form} is not the new assertion of
Theorem~\ref{t:main}. It is the specialization to the associated
hypersurface $X_0$ of the Aluffi--Parusi\'nski description of the
generalized Milnor number in terms of the Segre class of the singular
scheme. In the global algebraic setting, Aluffi's construction for a local
complete intersection uses the same auxiliary projective-bundle
hypersurface and its singular scheme; in the present local trivialization
this is precisely the scheme $Y$ above.  His
\cite[Corollary~2.6]{AluffiCSM} expresses the Milnor class in terms of
the Segre class of this auxiliary singular scheme; see also
\cite{Fullwood}. For a smooth underlying space, the same
Segre-class expression is encompassed by Liao's conormal-jet
formula \cite[Theorem~4.8]{Liao}; this is an antecedent for the
auxiliary lemma, not for the binomial Buchsbaum--Rim formula in
Theorem~\ref{t:main}.

The Cayley--Bedregal comparison in \cite[Theorem~1.7 and Lemma~3.5]{CCMS}
identifies the degree of the relevant Milnor class with $\mu(X,0)$.
The contribution of Theorem~\ref{t:main} is to express this degree
entirely in the Rees geometry of the single ambient module
$JM(f)+I_X\cO^r$, as the alternating binomial combination
\eqref{e:main-assoc} of its associated Buchsbaum--Rim
multiplicities.
\end{remark}

\subsection{Passage to the blow-up}
Set $n=\dim W=N+r-1$. By the standard blow-up expression for Segre
classes \cite[Corollary~4.2.2]{Ful}, if $s_k(Y,W)$ denotes the
component of dimension $k$, then
\[
s_k(Y,W)=(-1)^{n-k-1}\pi_*(D^{n-k}).
\]
Using $-D=\ell'-\ell$, we obtain
\[
\int_W\ell^k\cap s_k(Y,W)
=\int_D\ell^k(\ell'-\ell)^{n-1-k}.
\]
Consequently \eqref{e:segre-form} becomes
\begin{align*}
\mu(X,0)
&=\int_D(\ell'-\ell)^{r-1}
\sum_{k=0}^{N-1}\binom{N-1}{k}\ell^k
(\ell'-\ell)^{N-1-k}\\
&=\int_D(\ell'-\ell)^{r-1}(\ell')^{N-1},
\end{align*}
by the binomial theorem. Expanding the first factor gives
\[
\mu(X,0)=\sum_{j=0}^{r-1}(-1)^j\binom{r-1}{j}
\int_D\ell^j(\ell')^{N+r-2-j},
\]
which is \eqref{e:main}. Finally, since $\ell'-\ell=-D$,
\[
\mu(X,0)=(-1)^{r-1}\int_D(\ell')^{N-1}D^{r-1}
=(-1)^{r-1}\int_B(\ell')^{N-1}D^r,
\]
proving \eqref{e:main-blowup}.

\medskip\noindent\emph{The associated multiplicities.} We prove
Lemma~\ref{l:assoc} and deduce \eqref{e:main-assoc}. Both are read off
from the geometric theory of Kleiman and Thorup, applied over the
Noetherian local ring $\cO=\mathcal O_{\C^N,0}$, with
$G=\mathcal S=\operatorname{Sym}(\cO^r)$, $G'=\mathcal R(\cM)$ and the
graded $G$-module $G$ itself. Their schemes $P=\operatorname{Proj}(G)$
and $P'=\operatorname{Proj}(G')$ correspond to our analytic spaces $W$
and $Q$, respectively. The intersection numbers on the exceptional
divisor agree under this correspondence: the divisor is supported over
the closed point, and its cycle and tautological line bundles agree
with those of its analytic realization. We use the fundamental cycle
$[W]$ of dimension $n=N+r-1$ and the tautological classes $\ell$ and
$\ell'$. By
\cite[(5.1)]{KT} they put
\[
s^0=\int\ell^{n}[W]^{Z},\qquad
s^i=\int(\ell')^{i-1}\ell^{\,n-i}\,D\cdot b^\dagger[W]
\quad(1\le i\le n),
\]
where $Z$ is the center of the blow-up. Here $Z=Y$ is contained in the
fiber over the origin, so the $Z$-part of $[W]$ vanishes and $s^0=0$.
Moreover $b^\dagger[W]=[B]$, so that, comparing with \eqref{e:Ej},
\[
s^i=\int_D\ell^{\,n-i}(\ell')^{i-1}=E_{n-i}(\cM)\qquad(1\le i\le n).
\]
The associated multiplicities are defined in \cite[(7.1)]{KT} as the
partial sums
\[
e^j=\sum_{i=0}^{n-j}s^i=\sum_{i=1}^{n-j}E_{n-i}(\cM)
=\sum_{k=j}^{n-1}E_k(\cM)=\sum_{k=j}^{r-1}E_k(\cM),
\]
the last equality because $\ell^r=0$ gives $E_k=0$ for $k\ge r$.
Finally, by \cite[Remarks~(5.8)(iii) and (7.5)]{KT}, the geometric
associated multiplicity $e^j$ is the coefficient of the normalized monomial
\[
\frac{p^{n-j}q^j}{(n-j)!\,j!}
\]
in the Hilbert polynomial of $\Lambda(p,q)$. Thus the geometric
associated multiplicities coincide with those defined algebraically above.
This proves Lemma~\ref{l:assoc}; in
particular $e^j=0$ for $j\ge r$ and $e^0=e_{BR}(\cM)$, in agreement
with \eqref{e:BR}.

Substituting $E_j=e^j-e^{j+1}$ into \eqref{e:main} and using
$e^r=0$, the coefficient of $e^j$ becomes
\[
(-1)^j\binom{r-1}{j}+(-1)^j\binom{r-1}{j-1}=(-1)^j\binom rj,
\]
which is \eqref{e:main-assoc}.
\qed

\begin{remark}[The Buchsbaum--Rim sum]\label{r:BR}
The same intersection numbers appear, with different coefficients, in
the Buchsbaum--Rim multiplicity. In the Kleiman--Thorup formula,
\[
e_{BR}(\cM)=\sum_{j=0}^{N+r-2}
\int_D(\ell')^{N+r-2-j}\ell^j.
\]
Since $\ell^r=0$, this reduces to \eqref{e:BR}. By the computation
in the preceding proof, with the exponent $N+r-1$ in
place of $N-1$, the same number is
$$
e_{BR}(\cM)=\int_W(1+\ell)^{N+r-1}\cap s(Y,W),
$$
to be compared with \eqref{e:segre-form}. Thus
Theorem~\ref{t:main} extracts the Milnor number from the same
Rees-theoretic intersection data which compute the Buchsbaum--Rim
multiplicity, but with the alternating binomial weights dictated by
the codimension $r$.
\end{remark}

\section{Examples}

\begin{remark}\label{r:generic}
The class $\ell^{r-1}$ is the class of a fiber $B_0\times\{\varphi\}$,
and for general $\varphi$ the restriction of the blow-up to this fiber
is the blow-up of the ideal $J(g)+I_X$, where $g=\sum_i\varphi_if_i$.
Indeed, the restriction of $\rho(\cM)$ to $B_0\times\{\varphi\}$ is
generated by $f_1,\dots,f_r$ and the partial derivatives of $g$, that is,
it is $J(g)+I_X$; and the preimage of $B_0\times\{\varphi\}$ in $B$ has
no extra component inside $D$, since for general $\varphi$ the fibre of
$D\to\PP^{r-1}$ over $\varphi$ has dimension at most $N-1$, while every
component of the preimage has dimension at least $N$.
Since $\ell'=-D$ on that fiber,
$E_{r-1}(\cM)=e^{r-1}(\cO^r/\cM)=e\bigl(J(g)+I_X\bigr)$, the Samuel
multiplicity of this ideal of $\cO$.
\end{remark}

\begin{example}[Hypersurfaces]
For $r=1$ the theorem reads $\mu=e^0(\cO/\cM)=E_0(\cM)=e(J(f)+(f))$.
The function $f$ is integral over $J(f)$: for every analytic arc
$\phi$, the identity $(f\circ\phi)'=\sum_j(\partial f/\partial x_j\circ\phi)\,\phi_j'$
gives $\operatorname{ord}(f\circ\phi)>\operatorname{ord}(J(f)\circ\phi)$
whenever $f\circ\phi\not\equiv0$. If $f\circ\phi\equiv0$, the
non-strict inequality holds with the convention $\operatorname{ord}(0)=\infty$.
The arc criterion therefore gives $f\in\overline{J(f)}$.
Hence $e(J(f)+(f))=e(J(f))$. Since the singularity is isolated, the
partial derivatives of $f$ form a system of parameters of the
Cohen--Macaulay ring $\cO$, so $e(J(f))=\dim_{\C}\cO/J(f)$. Thus the
theorem recovers the classical formula $\mu=\dim_{\C}\cO/J(f)$.
\end{example}

\begin{example}[Corank one]\label{ex:one}
Let $f=(x^2+y^2,z)$ in $\C^3$, so that $X$ is a node in the plane
$z=0$ and $\mu=1$. The ideal \eqref{e:idealY} is
$(x^2+y^2,\,z,\,\varphi_1x,\,\varphi_1y,\,\varphi_2)$, so $Y$ is the
reduced point $x=y=z=0$, $[\varphi]=[1:0]$, and $s(Y,W)=[pt]$. The
theorem gives $\mu=1$. In terms of the $E_j$: $e_{BR}(\cM)=1$ by
Remark~\ref{r:BR}; for a general combination $g=a(x^2+y^2)+bz$ the
ideal $J(g)$ is the unit ideal, so $E_1=0$ and $E_0=1$; and
$\mu=E_0-E_1=1$. In terms of the associated multiplicities,
$e^0=1$, $e^1=0$ and $\mu=e^0-2e^1=1$. Here $e^1=0$ because $\cM$
contains the unit vector $e_2$.
\end{example}

\begin{example}[Corank two]\label{ex:two}
Let $f=(x^2,y^2)$ in $\C^2$, so that $N=r=2$, $X$ is a point of
multiplicity four, and $\mu=3$. We compute in two independent ways.

\emph{Through the Segre class.} The ideal \eqref{e:idealY} is
$(x^2,y^2,\varphi_1x,\varphi_2y)$. In the chart $\varphi_1=1$,
$\varphi_2=u$, it is $(x,\,y^2,\,uy)$: the line $x=y=0$ with an
embedded point at $u=0$; there is another embedded point at
$[\varphi]=[0:1]$. Since the ideal is $(x)$ plus an ideal in the
variables $y,u$, the Segre class is that of the scheme
$(y^2,uy)=y\cdot(y,u)$ in the surface $x=0$, which by the residual
formula \cite[Proposition~9.2]{Ful} is, in this chart, the class of
the line plus that of the embedded point.
The line has trivial normal bundle in $W$, and the symmetric
computation in the chart $\varphi_2=1$ gives the second embedded point.
Hence $s(Y,W)=[\PP^1]+2[pt]$ and
$$
\mu=\int(1+\ell)\cap\bigl([\PP^1]+2[pt]\bigr)=1+2=3 .
$$

\emph{Through the numbers $E_j$.} Here
$\cM=(x,y^2)e_1\oplus(y,x^2)e_2$, a direct sum of two ideals $I_1$,
$I_2$ of $\cO_{\C^2,0}$. Its Buchsbaum--Rim multiplicity is
$e(I_1)+e(I_1|I_2)+e(I_2)=2+1+2=5$, where $e(I_1|I_2)$ is the mixed
multiplicity. By Remark~\ref{r:generic},
$E_1=e(I_1+I_2)=e(\mathfrak m)=1$, so $E_0=4$, and
$$
\mu=E_0-E_1=4-1=3 .
$$
Equivalently $e^0=5$, $e^1=1$ and $\mu=e^0-2e^1=3$, in agreement with the local class $3[pt]-[\PP^1]$ of \cite[Example~3.10]{CCMS}; the value
$e^1=e(I_1+I_2)$ agrees with the direct-sum formula of \cite{Hayasaka}.
The first computation also gives
$e_{BR}(\cM)=\int(1+\ell)^3\cap([\PP^1]+2[pt])=3+2=5$, in agreement
with Remark~\ref{r:BR}.
\end{example}

\begin{example}[Four lines in $\C^3$]\label{ex:S5}
Let $f=(Q_1,Q_2)$ with $Q_1=x^2+y^2+z^2$ and $Q_2=ax^2+by^2+cz^2$,
where $a,b,c$ are distinct. Then $X$ is the cone over the four base
points of the pencil of conics: four lines in general position in
$\C^3$, the space curve singularity $S_5$. Here $N=3$, $r=2$,
$df(0)=0$, and $\mu=5$; indeed, by the L\^e--Greuel formula~\cite{Le,Greuel},
$\mu(X)+\mu(\{Q_1=0\})=\dim\cO/(Q_1,xy,xz,yz)=6$.

Its local Cayley--Bedregal class is $5[\mathrm{pt}]-[\PP^1]$ by
\cite[Theorem~3.6]{CCMS}; here $\mu$ is recovered from the associated
multiplicities of $\cM$.
The module $\cM$ is generated by $x(1,a)$, $y(1,b)$, $z(1,c)$ and by
the four elements $Q_ie_k$.

\emph{The number $E_1$.} A general member $g$ of the pencil is a
nondegenerate quadric, so $J(g)=\mathfrak m$ and, by
Remark~\ref{r:generic}, $E_1=e(\mathfrak m)=1$.

\emph{The Buchsbaum--Rim multiplicity.} Take the explicit submodule
$\cM'\subset\cM$ generated by the columns of
$$
A=\begin{pmatrix}
x&y&z&0\\
ax&by&cz&Q_1
\end{pmatrix}.
$$
We claim that $\cM'$ is a reduction of $\cM$. By the curve criterion
for integral closure of modules \cite{GaffneyIC}, it suffices to
check that every additional generator $Q_ie_k$ belongs to
$\phi^*\cM'$ along every analytic arc
$\phi:(\C,0)\to(\C^3,0)$. The constant arc is immediate. For a
nonconstant arc, let $\nu$ be the minimum of the orders of $x,y,z$;
then every $Q_i\circ\phi$ has order at least $2\nu$.
If two coordinates have order $\nu$, their two columns generate
$t^\nu\cO_1^2$, since $a,b,c$ are distinct. If only one does, say
$x$, then $Q_1\circ\phi=t^{2\nu}v(t)$ with $v(0)\neq0$.
The first and fourth columns then generate a module containing
$t^{2\nu}\cO_1^2$: their constant directions $(1,a)$ and $(0,1)$
are independent. The same argument applies when $y$ or $z$ alone
has minimum order. Thus each $Q_ie_k$ is integral over $\cM'$,
proving the claim.

The ideal $I_2(A)$ of maximal minors is
$$
I_2(A)=(xy,xz,yz,xQ_1,yQ_1,zQ_1)
      =(xy,xz,yz,x^3,y^3,z^3).
$$
It is $\mathfrak m$-primary, so $\cM'$ has finite colength. Since
$\cO$ is Cohen--Macaulay and $\cM'$ has $N+r-1=4$ generators,
the parameter-module formula of Buchsbaum--Rim gives
$$
e_{BR}(\cM)=e_{BR}(\cM')
=\operatorname{length}(\cO^2/\cM')
=\operatorname{length}(\cO/I_2(A));
$$
see \cite[\S2.4, p.~207, and \S\S4.3--4.5, p.~223]{BR}.
The last quotient has basis $1,x,y,z,x^2,y^2,z^2$, and hence
$e_{BR}(\cM)=7$.

\emph{Conclusion.} By \eqref{e:BR}, $E_0=7-1=6$, and
Proposition~\ref{p:geometric} gives
$$
\mu=E_0-E_1=6-1=5 ,
$$
as it should; equivalently $\mu=e^0-2e^1=7-2=5$. In terms of the Segre class, the scheme $Y$ is the line
$\{0\}\times\PP^1$ with an embedded point over each of the three
singular members of the pencil, and both
$\mu=\int(1+\ell)^2\cap s(Y,W)=5$ and
$e_{BR}(\cM)=\int(1+\ell)^4\cap s(Y,W)=7$ correspond to
$s(Y,W)=[\PP^1]+3[pt]$.
\end{example}

\begin{remark}[The localized Cayley--Bedregal class]
For $r=2$ and $df_0=0$, the local class in \cite[Theorem~3.6]{CCMS}
has the form $\mu_0[\mathrm{pt}]-\mu_1[\PP^1]$, where
$\mu_0=\mu(X,0)$ and $\mu_1$ is the Milnor number of a general
linear combination of the two defining equations. Theorem~\ref{t:main}
recovers $\mu_0$ from the associated Buchsbaum--Rim multiplicities of
$\cM$. In Examples~\ref{ex:two} and~\ref{ex:S5} one checks that
$e^1(\cO^2/\cM)=\mu_1=1$. When $g$ has an isolated singularity, one
always has $e^1\le\mu_1$, since $e^1=e(J(g)+I_X)$ by
Proposition~\ref{p:last} and $J(g)\subset J(g)+I_X$, with equality if
$I_X$ is contained in the integral closure of $J(g)$; we do not know
whether equality holds in general.
\end{remark}

\section{Comparison with the L\^e--Greuel formula}
Assume that $d\geq1$. Let $JM(X)\subset\cO_X^r$ be the Jacobian module of $X$, the image of
$JM(f)$. It has finite colength.  The module-theoretic form of the
L\^e--Greuel formula~\cite{Le,Greuel}, due to Gaffney \cite{Gaffney} (see also
\cite{GK}), is
\begin{equation}\label{e:gaffney}
e_{BR}(JM(X))=\mu(X,0)+\mu(X\cap H,0),
\end{equation}
for a general hyperplane $H$ (equivalently, one which is not a
limiting tangent hyperplane).  The left-hand side is the top polar
multiplicity of $X$.  Iterating \eqref{e:gaffney} over successive
generic hyperplane sections expresses $\mu$ recursively as an
alternating sum of Buchsbaum--Rim multiplicities of the corresponding
Jacobian modules.  Theorem~\ref{t:main} is of a different nature: it
uses a single module on the ambient space $\C^N$, and the alternating
sum runs over the $r$ associated multiplicities of that single
module.  Combining the two formulas gives
$$
\mu(X\cap H,0)=e_{BR}(JM(X))-
\sum_{j=0}^{r-1}(-1)^j\binom rj\,e^j(\cO^r/\cM).
$$
This still involves the multiplicity of the Jacobian module on
$X$, in addition to the intersection data of the ambient module.

\section*{AI-use declaration}
ChatGPT (OpenAI) and Claude (Anthropic) were used during the preparation of this manuscript to
assist with exposition and to identify mathematical arguments and
bibliographic details requiring verification. The authors reviewed the
suggestions and take full responsibility for the statements, proofs, and
references in the final manuscript.

\end{document}